\documentclass{article}
\usepackage{graphicx}
\usepackage{hyperref}
\usepackage{amsmath}
\usepackage{amssymb}
\usepackage{amsthm}
\usepackage{forest}
\usepackage{algorithm}
\usepackage{enumitem}
\usepackage{algpseudocode}
\usepackage{booktabs}
\usepackage{multirow} 

\newcommand{\bigo}{\mathcal{O}}
\newcommand{\tbigo}{\widetilde \bigo}

\newcommand{\equal}{=}
\newcommand{\N}{\mathbb{N}}
\newcommand{\Z}{\mathbb{Z}}
\newcommand{\F}{\mathbb{F}}

\newcommand{\primes}{\mathbb{P}}

\DeclareMathOperator{\ord}{ord}
\DeclareMathOperator{\poly}{poly}

\newlist{inputoutputlist}{itemize}{1}
\setlist[inputoutputlist]{label=--,topsep=0pt,leftmargin=20pt}

\newtheorem{theorem}{Theorem}[section]
\newtheorem{prop}[theorem]{Proposition}
\newtheorem{lemma}[theorem]{Lemma}
\newtheorem{cor}[theorem]{Corollary}

\newtheorem{remark}[theorem]{Remark}

\newtheorem{conjecture}[theorem]{Conjecture}
\newtheorem*{acknowledgements*}{Acknowledgements}

\theoremstyle{definition}
\newtheorem{rem}[theorem]{Remark}

\title{An exponent one-sixth factoring algorithm\\ for balanced semiprimes}
\author{Erik Mulder$^1$, Markus Hittmeir$^2$ 
\vspace{.2cm}\\
\footnotesize
$^1$Department of Informatics, University of Bergen, Bergen, Norway; \texttt{erik.mulder@uib.no}\\
\footnotesize
$^2$NORCE Analytics, NORCE Research AS, Bergen, Norway; \texttt{mahi@norceresearch.no}}
\date{}

\begin{document}

\maketitle

\begingroup \makeatletter 
\renewcommand{\@makefntext}[1]{#1} 
\footnotetext{
\hspace*{1.5em}\emph{2020 Mathematics Subject Classification.} Primary: 11Y05, Secondary: 11Y16.\\
\hspace*{1.5em}The authors were supported by the Research Council of Norway (grant 357539).
} 
\makeatother 
\endgroup

\begin{abstract}
\noindent
We present a novel and deterministic algorithm for the factorization of semiprime numbers $n=pq$, where $p<q$. Conditional on a conjecture about the existence of small $a,b\in\N$ such that $ap-bq$ has a divisor around $q^{1/3}$, we prove that we can factor $n$ in time $\mathcal{O}(q^{1/3+o(1)})$. For balanced semiprimes with $q\in \mathcal{O}(n^{1/2})$, this implies a conditional runtime cost of $\mathcal{O}(n^{1/6+o(1)})$. The core idea is a new strategy for comparing and matching inverse elements modulo the unknown $p-1$ and $q-1$ without computing these inverses directly. We provide heuristic and numerical evidence to support the conjecture, an implementation of our method in Magma, and a variant for the case where the prime difference $q-p$ is particularly small.
\end{abstract}

\section{Introduction}
There are a lot of different algorithms for the task of finding the prime factorization of a natural number $n$. Special-purpose methods like Fermat's algorithm, Pollard's $\rho$- and $p-1$-algorithms, and the elliptic curve method succeed if $n$ or its divisors satisfy certain properties. General-purpose methods like the quadratic sieve or the number field sieve are suitable for any number $n$, and the latter has the fastest average and expected runtime for large numbers with around 100 decimal digits or more. The monographs \cite{riesel1994factoring} and \cite{wagstaff2013factoring} provide an overview on these methods. 

A more theoretical approach to the problem of integer factorization asks for general-purpose and deterministic algorithms with rigorously proved runtime complexities. Trial division, the brute-force search for divisors, takes around $n^{1/2}$ steps to factor $n$. In 1974, Lehman \cite{lehman1974factoring} presented a method that improved this bound significantly to $n^{1/3}$. Shortly after Lehman's work, Pollard \cite{pollard1974theorems} and Strassen \cite{strassen1977factoring} published factorization algorithms that run in around $n^{1/4}$ steps. Several other deterministic and rigorous techniques with the runtimes $n^{1/3}$ or $n^{1/4}$ have been presented (e.g., \cite{coppersmith1997roots}, \cite{lenstra1984divisors}, \cite{mckee1996old}). There is also a deterministic algorithm from 1971 due to Shanks \cite{shanks1971grh} that, conditional on the General Riemann Hypothesis, takes around $n^{1/5}$ steps. But in terms of fully rigorous and unconditional results, the exponent $1/4$ remained the state-of-the-art for about four decades. 

In a recent series of papers (\cite{hittmeir2021time}, \cite{harvey2021factoring}, \cite{harvey2022log}), the runtime of deterministic and rigorous integer factorization has been improved to $n^{1/5}$. The main idea of the currently best method is based on a fusion of Lehman's algorithm with ideas and techniques from Pollard's and Strassen's approaches. Let $n=pq$ be a semiprime number, i.e., a product of two distinct primes $p$ and $q$, where $p<q$. Pollard and Strassen applied polynomial arithmetic and multipoint evaluation techniques to process the complete search interval $[2,n^{1/2}]$ for the smaller factor $p$ of $n$, allowing for a square-root speed-up in the handling of all possible candidates. Lehman, on the other hand, observed that we may search for linear combinations $ap+bq$ of the divisors of $n$ in much smaller intervals. If we find $ap+bq$, we can factor $n$ immediately. The core idea of \cite{hittmeir2021time} was to apply polynomial arithmetic techniques to speed up the search for these linear combinations in Lehman's intervals, which allowed to improve the original runtime bound of $n^{1/3}$ to $n^{2/9}$, and eventually to $n^{1/5}$.

Considering the mentioned square-root speed-up of trial division's $n^{1/2}$ steps to the $n^{1/4}$ steps required in the approaches by Pollard and Strassen, it is natural to ask whether a similar improvement from $n^{1/3}$ to $n^{1/6}$ is possible for Lehman's algorithm, or for any of the other existing approaches with runtimes around $n^{1/3}$. The present paper makes progress towards this goal by proposing a deterministic algorithm with conjectured runtime complexity around $q^{1/3}$. If $n$ is balanced, meaning that the larger prime factor $q$ is around the size of $n^{1/2}$, then this runtime amounts to $n^{1/6}$. Like Shanks' mentioned method from 1971, our runtime is conditional on an unproved conjecture. Our main idea can be seen as an improvement of the algorithm discussed in Section 5 of \cite{mckee1996old}, and is also based on the search for a linear combination $ap+bq$. Considering
\[
(ap+bq)^2 - (ap-bq)^2 = 4abn,
\]
we are looking for $a,b\in\N$ such that $ap-bq$ is divisible by some prime $m$ of size around $q^{1/3}$. Our results rely on a conjecture about the existence of sufficiently small $a$ and $b$ for which such $m$ exists. If this is the case, we can obtain two candidates for $ap+bq\bmod m^2$ from the equation. Using a set of prime moduli $m$ on the one hand, and standard bounds for $ap+bq$ on the other hand, there is a way to drastically speed up the search for $ap+bq$. A core element of this algorithm is a new procedure for deterministically finding elements $\alpha$ modulo $n$ for which the multiplicative order is both large and coprime to a set of given primes. However, the most important ingredient is a novel technique for finding matches between elements of the shape $\alpha^{x/y}$ modulo a divisor $p$ of $n$, without the need to compute the inverse of $y$ modulo $p-1$ directly. Both the construction of elements of large order and the method for matching fractions modulo $p-1$ may be of independent interest.

\noindent
\textbf{Overview.} Section 2 provides a more detailed outline of the main algorithm. Section 3 discusses preliminary results used in later sections. Section 4 establishes the technique for matching fractions modulo $p-1$ mentioned above. Section 5 concerns procedures for finding elements of large multiplicative order modulo $n$. Section 6 contains the proof of our main result. Section 7 provides heuristic and numerical evidence for the conjecture, and a proof-of-concept implementation of the main algorithm. Section 8 presents a variant for the case where the prime difference $q-p$ is very small. Finally, Section 9 discusses further applications of the method established in Section 4.

\noindent
\textbf{Notation.} Unless stated otherwise, $n=pq$ denotes a semiprime with the prime factors $p$ and $q$, where $p<q$. Since we only analyze runtime costs up to logarithmic factors, we often write $g(x) \in \tbigo(f(x))$ when $g(x) \in \bigo(f(x) \log(f(x))^c)$ for some constant $c$. Furthermore, we write $g(x) \in \bigo(\poly(f(x)))$ when $g(x) \in \bigo(f(x)^c)$ for some constant $c$.
For positive coprime integers $s,t$, we write $\ord_s(t)$ for the order of $t$ in the multiplicative group $(\Z/s\Z)^*$.
Finally, $\primes$ denotes the set of primes.

\begin{acknowledgements*}
    \normalfont
    The authors would like to thank David Harvey for the helpful discussions during his visit to Bergen in the summer of 2026.
\end{acknowledgements*}

\section{Outline of the algorithm}
\label{s:outline}

While the method is fastest when the factors $p$ and $q$ of $n$ are about the same size, we will first present the algorithm in the general case.
We will assume that we have access to a rough estimate $q_0$ of $q$, in the form of $q \leq q_0 < 2q$. Since this is not always the case, we will loop over all $\bigo(\log(n))$ guesses for $q_0$ in our main algorithm.

Fix some small positive integers $a,b$.
Note that
\begin{equation}
\label{eqn:difference_of_squares}
    (ap+bq)^2 - (ap-bq)^2 = 4abn.
\end{equation}
Suppose there exists a divisor $m$ of $ap-bq$ of size roughly $q_0^{1/3}$, then 
\[ (ap+bq)^2 = 4abn \bmod m^2. \]
Compute all values $c_m$ such that $c_m^2 = 4abn \bmod m^2$.
For simplicity, we will assume here that $m$ is prime and that $m \nmid 4abn$. Then there are only two values of $c_m \bmod m^2$, and one of them satisfies $c_m\equiv ap+bq\bmod m^2$.
Suppose that we have chosen the right square root $0 \leq c_m < m^2$.
Then there exists an integer $k$ such that
\begin{equation}
\label{eqn:ap+bq}
    ap+bq = c_m + k m^2
\end{equation}
where $0 \leq k \leq (a+b)q_0^{1/3}$, because $0 \leq ap+bq \leq (a+b)q_0$ and $m^2 \geq q_0^{2/3}$.

The assumption that $ap-bq$ has a divisor $m$ of size $q_0^{1/3}$ will not always hold. The runtime analysis of our algorithm is conditional on the existence of small $a$ and $b$ that satisfy the assumption.
All other parts of the article are completely unconditional and deterministic.
To be more concrete, we will rely on the following conjecture.
\begin{conjecture}
\label{conjecture}
    There exists an absolute constant $c>0$ such that, for every pair of primes $p,q$ with $p<q$, there exists a pair of integers $1 \leq a,b \leq \log^c(pq)$ such that $ap-bq$ has a prime divisor in the interval $[(2q)^{1/3}, 2q^{1/3}]$. 
\end{conjecture}
In Section \ref{s:bounds_on_a_b}, we will provide heuristic and numerical evidence to support the truth of this statement. The constants in the endpoints of the interval containing the prime divisor are somewhat arbitrary, and have been chosen to simplify the analysis in the later sections.

Assume for the remainder of this section that we have a suitable pair $(a,b)$ satisfying the conditions in Conjecture \ref{conjecture}.
Even then, we do not know $m$ exactly, only that it is of size $q_0^{1/3}$. We will thus consider every prime $m$ in the interval $[q_0^{1/3}, 2q_0^{1/3}]$.
Note that the interval from Conjecture \ref{conjecture} is a subset of this interval.
For each $m$, we can compute the corresponding square roots $c_m$ (if they exist), and there will be $\tbigo(q^{1/3})$ square roots in total.

We will now apply a strategy that was introduced in \cite{hittmeir2021time} and also used in subsequent deterministic factorization algorithms, such as \cite{harvey2022log}. As a consequence of our assumption and \eqref{eqn:ap+bq}, there exist integers $m,k$ of size around $q_0^{1/3}$ such that
\[ a+bn - c_m = ap+bq - c_m = k m^2 \bmod (p-1). \]
For every $\alpha\in\N$ coprime to $n$, it thus holds that
\begin{equation}
\label{eqn:alpha_match}
    \alpha^{a+bn - c_m} = \alpha^{k m^2} \bmod p.
\end{equation}
We cannot compute these values modulo $p$ directly, but we may compute them modulo $n$. If they are equal modulo $p$, then
\[ \gcd(\alpha^{a+bn - c_m} - \alpha^{k m^2}, n)>1. \]
We are hence able to identify matches in \eqref{eqn:alpha_match} by working modulo $n$. There are additional conditions that need to be satisfied, such as $\alpha$ being an element of large multiplicative order modulo $n$. But the main idea and the core of our algorithm is to find a factor of $n$ by solving \eqref{eqn:alpha_match}.

We continue assuming that $a$ and $b$ are fixed. On the left-hand side of \eqref{eqn:alpha_match}, there are $\tbigo(q^{1/3})$ values that we can compute easily in $\tbigo(q^{1/3})$.
However, the right-hand side has $\tbigo(q^{2/3})$ different values, since both $k$ and the modulus $m$ vary.
If we could move the factor $m^2$ to the left-hand side by computing $m^{-2} \bmod \ord_n(\alpha)$, then both sides would have $\tbigo(q^{1/3})$ values. However, this is not possible without knowledge of  $\ord_n(\alpha)$.
In Section \ref{s:find_match}, we will present a technique that allows us to find a solution in $\tbigo(q^{1/3})$ anyway.

Solving \eqref{eqn:alpha_match} will give us the value of $ap+bq$ as an integer, from which $p,q$ can easily be computed by solving a univariate quadratic equation.
Thus, the main result we will prove is the following.

\begin{theorem}
\label{thm:main_result}
    Let $n=pq$ be a semiprime with $p < q$.
    Then there is a deterministic algorithm that, conditional on Conjecture \ref{conjecture}, factors $n$ in $\tbigo(q^{1/3})$ time.
\end{theorem}

We now state the complexity of our algorithm for balanced semiprimes. These are commonly used as public moduli in cryptosystems such as RSA.

\begin{cor}
    Let $n=pq$ with $p < q$ be a balanced semiprime, which means that $q \in \bigo(n^{1/2})$.
    Then there is a deterministic algorithm that, conditional on Conjecture \ref{conjecture}, factors $n$ in $\tbigo(n^{1/6})$ time.
\end{cor}

As long as $q < n^{3/5 - o(1)}$, the algorithm from Theorem \ref{thm:main_result} is asymptotically faster than the currently fastest deterministic factorization method in \cite{harvey2022log}. One big difference is of course that the algorithm in \cite{harvey2022log} is fully unconditional. In addition, it holds for general numbers $n$, not only for semiprimes. However, we may also extend our result on semiprimes to general composites.

\begin{cor}
    Let $n$ be a composite integer and let $q$ be the largest prime factor of $n$.
    Then there is a deterministic algorithm that, conditional on Conjecture \ref{conjecture}, completely factors $n$ in $\tbigo(q^{1/3} + \min(q^{1/2}, n^{1/6}))$ time.
\end{cor}

\begin{proof}
    For any $0 < \alpha < 1$, we can use \cite[Theorem 1]{pollard1974theorems} to find all divisors of $n$ below $n^{\alpha}$ in $\tbigo(n^{\alpha/2})$ time.
    We scan the intervals $[1,2^i]$ for factors of $n$ iteratively up to $i = \lceil \log_2(n)/3 \rceil$, or until $n$ is completely factored.
    If $q < n^{1/3}$, then this will factor $n$ completely in $\tbigo(q^{1/2})$ time.
    Otherwise, the runtime of this step is bounded by $\tbigo(n^{1/6})$.
    Remove all factors that were found from $n$.
    If $n$ is not equal to 1, then $n$ has at most two prime factors, since we have searched for divisors of $n$ up to $n^{1/3}$.
    The primality of $n$ can be determined in polynomial time with the AKS test \cite{agrawal2004primes}.
    If $n$ is not prime, then we check if $n$ is a square by computing $\sqrt{n}$. If this is not the case, $n$ must be semiprime and we may factor $n$ using Theorem \ref{thm:main_result} in $\tbigo(q^{1/3})$.
\end{proof}

\section{Preliminaries}
\label{s:preliminaries}
We state and cite some results needed in later sections of the paper. Just like Lehman \cite{lehman1974factoring}, we will search for the value of a linear combination $ap+bq$ of the divisors $p$ and $q$ of $n$, where $a,b$ are known integers. The following lemma shows that one can easily factor $n$ once that value is known.

\begin{lemma}
\label{lem:lehman_factoring}
    Suppose $n=pq$ and suppose we know integers $a,b,t \in \bigo(n)$ with $\gcd(ab,n) = 1$.
    We can test whether $t = ap+bq$, and if so factor $n$, in $\tbigo(\log(n))$.
\end{lemma}
\begin{proof}
    We can construct $f(x) = x^2 - tx + abn$ in $\tbigo(\log(n))$.
    We see that if $t = ap + bq$, then $f = (x - ap)(x - bq)$.
    Furthermore, we can factor $f(x)$ in $\tbigo(\log(n))$ by computing the square root of the discriminant and using the quadratic formula.
    If this provides us roots $r_1,r_2 \in \Z$, then computing $\gcd(r_1,n)$ and $\gcd(r_2,n)$ in $\tbigo(\log(n))$ will factor $n$ in the case that $t = ap + bq$, since $\gcd(ab,n) = 1$.
\end{proof}

As mentioned in Section \ref{s:outline}, we have to compute all square roots $c_m$ of $4abn$ modulo $m^2$ for all $m$ in intervals of the shape $I := \primes \cap [q_0^{1/3}, 2q_0^{1/3}]$, where $q_0$ is an approximation for $q$.
In other words, we want to solve the equation $f(x) = x^2 - 4abn = 0 \bmod m$ for all primes $m$ in $I$.
It turns out this is possible to do in \textit{amortized} deterministic polynomial time per prime $m$ \cite[Theorem 3.1]{altman2025deterministic}.
This is done by simply evaluating $f(x)$ at all integer values $x$ in $[0, 2q_0^{1/3}]$ and then finding all small prime factors of $f(x)$ in a quick fashion.
Here, product trees and fast arithmetic are heavily used, just like in the remainder of this paper.

\begin{prop}
\label{prop:amortized_root_finding}
    Let $a,b,n,q_0$ be integers, where $a,b \in \bigo(n)$ and $q_0 \geq \sqrt{n}$. Define $f(x) = x^2 - 4abn$.
    Then there is a deterministic algorithm that finds all roots of $f(x) = 0 \bmod m$ for all primes $m \leq 2q_0^{1/3}$ in $\tbigo(q_0^{1/3})$.
\end{prop}
\begin{proof}
    This is Theorem 3.1 in \cite{altman2025deterministic}.
\end{proof}

\begin{cor}
\label{cor:find_all_tuples}
    Let $a,b,n,q_0$ be integers, where $a,b \in \bigo(n)$ and $q_0 \geq \sqrt{n}$.
    Define $I := \primes \cap [q_0^{1/3}, 2q_0^{1/3}]$.
    Then there is a deterministic algorithm that runs in $\tbigo(q_0^{1/3})$, which for all $m \in I$, finds all tuples $(m,c_m \bmod m^2)$ such that $c_m^2 = 4abn \bmod m^2$.
    The number of tuples is bounded by $\tbigo(q_0^{1/3})$.
\end{cor}
\begin{proof}
    First, we use Proposition \ref{prop:amortized_root_finding} to find all $c_m \bmod m$ for all $m \in I$. Note that since $m$ is prime, there are at most two values of $c_m \bmod m$ per $m$.
    If $m \nmid 4abn$, then we can use Hensel lifting to get the two values of $c_m \bmod m^2$, which takes polynomial time per $m$ \cite[Algorithm 9.22]{gerhard2013modern}.
    However, there can exist exceptional primes $m \in I$ such that $m \mid 4abn$.
    If $m^2 \nmid 4abn$, then we get zero tuples modulo $m^2$.
    Otherwise, we get $m$ tuples, namely $(m, sm \bmod m^2)$, for $s = 0, \dots, m-1$.
    Due to the sizes of $a,b,n$ and $q_0$, there are at most a constant number of such exceptional primes.
    Hence, the total count of tuples is bounded by $\tbigo(q_0^{1/3})$.
\end{proof}

We will now cite three results that concern the computation of an element of large multiplicative order in Section \ref{s:large_order}.

\begin{lemma}
	\label{lem:bsgs}
	Given as input integers $n \geq 2$, $D \geq 1$ and $\alpha \in (\Z/n\Z)^*$, there exists a deterministic algorithm to determine if $\ord_n(\alpha) \leq D$,
	and if so compute $\ord_n(\alpha)$, in time $\tbigo(\sqrt{D}\log(n))$.
\end{lemma}

\begin{proof}
    This result is based on the well-known babystep-giantstep method. For a recent reference, see Lemma 2.1 in \cite{harvey2026deterministic}.
\end{proof}

\begin{lemma}
	\label{lem:porder}
	Let $n \geq 2$ and $\beta \in (\Z/n\Z)^*$, and put $m := \ord_n(\beta)$. Then
	\[
	\ord_p(\beta) = m \qquad \text{for all primes $p$ dividing $n$}
	\]
	if and only if
	\[
	\gcd(\beta^{m/r} - 1, n) = 1 \qquad \text{for all primes $r$ dividing $m$}.
	\]
\end{lemma}
\begin{proof}
	This is Lemma 2.3 in \cite{hittmeir2018babystep}.
\end{proof}

Once we know a divisor of $p-1$ for a factor $p$ of $n$, the following result allows to find a factor of $n$ more efficiently.

\begin{prop} \label{prop:factor_using_residue}
    Let $n,s,r\in\N$ such that $s\geq n^{c}$ for some $0<c\leq 1/(4r)$, and $\gcd(s,n)=1$.
    Then there exists a deterministic algorithm that finds all $r$-th power divisors of $n$ that equal $1$ modulo $s$, and runs in time $\tbigo(n^{1/(4r)-c})$.
\end{prop}
\begin{proof}
    This is Theorem 3.2 in \cite{oznovich2026order}.
\end{proof}

Finally, we will need the following two results for comparing lists of elements and finding all matches, both modulo $n$ and modulo its prime factors.

\begin{prop} \label{prop:bsgs_mod_n}
    Let $n\in\N$ and let $v_1,\ldots, v_m, u_1,\ldots, u_\kappa\in\Z/n\Z$, where $m, \kappa \in \bigo(n)$. Assume that the $v_i$, $1\leq i \leq m$ are pairwise distinct. Then there exists a deterministic algorithm that finds all $(v_i,u_j)$ such that $v_i\equiv u_j\bmod n$. Its runtime complexity is $\tbigo((m+\kappa) \log^2 n)$.
\end{prop}

\begin{proof}
    We first apply merge sort (\cite[Section 5.2.4]{Knuth1998TAOCP3}) to both lists. Due to the $v_i$ being pairwise distinct, there cannot be more than $\kappa$ matches between the lists. After sorting them, we can easily find these matches in the claimed runtime complexity.
\end{proof}

\begin{prop} \label{prop:bsgs_mod_primes}
    Let $n=pq$ be a semiprime, let $\kappa,m \in \bigo(n)$ be positive integers and let $\alpha\in (\Z/n\Z)^*$ with $\ord_n(\alpha)\geq \kappa$.
    Suppose furthermore that we have elements $v_1,\ldots, v_m$, such that $v_j\not\equal \alpha^i \bmod n$ for all $0 \leq i \leq \kappa - 1$ and $1 \leq j \leq m$.
    If there exist $i,j$ such that $v_j\equiv \alpha^i\bmod p$ or $v_j\equiv \alpha^i\bmod q$, then there is a deterministic algorithm that returns $p$ and $q$, which runs in $\tbigo((m+\kappa)\log^3 n)$.
\end{prop}

\begin{proof}
    This is Algorithm 4.1 together with Proposition 4.2 in \cite{harvey2022log}.
\end{proof}

\section{Finding a solution of \eqref{eqn:alpha_match} in $\tbigo(q_0^{1/3})$}
\label{s:find_match}
Our set of moduli $m$ is the primes in the range $I := \primes \cap [q_0^{1/3}, 2q_0^{1/3}]$.
One could also choose to take a larger interval, like $\primes \cap [q_0^{1/3}, q_0^{1/3 + \varepsilon}]$ for some fixed $\varepsilon > 0$, or even consider all numbers in $[q_0^{1/3}, q_0^{1/3 + \varepsilon}]$, not only primes. We will prove our main results by using the interval $I$, but we will make use of the other options in the variant of the method discussed in Section \ref{s:unbalanced_case}.

Let $P$ be the product of all integers in $I$. Then $\log(P) \in \tbigo(q_0^{1/3})$.
Similar to \cite{harvey2022log}, we will need an element $\alpha$ that has large multiplicative order modulo $n$. However, our element $\alpha$ will have the additional constraint that
\begin{equation}
\label{eqn:alpha_gcd}
    \gcd(\ord_n(\alpha), P) = 1.
\end{equation}
In Section \ref{s:large_order}, we will show how one can deterministically construct such $\alpha$ in $\tbigo(q_0^{1/3})$.
As a consequence of \eqref{eqn:alpha_gcd}, equation \eqref{eqn:alpha_match} is equivalent to
\begin{equation}
\label{eqn:alpha_match2}
    \alpha^{\frac{P^2}{m^2}(a+bn - c_m)} = \alpha^{k P^2} \bmod p.
\end{equation}

Using this formulation, the elements on the right-hand side can easily be computed modulo $n$ in $\tbigo(q_0^{1/3})$. But now the left-hand side is much more difficult, because computing all powers $\alpha^{P^2/m^2} \bmod n$ takes $\tbigo(q_0^{2/3})$ when you compute them separately for each $m$.
However, we will now show that all those powers can be computed in $\tbigo(q_0^{1/3})$ for all $m$ combined.
It is then easy to compute all $\alpha^{(P^2/m^2)(a+bn - c_m)} \bmod n$ in $\tbigo(q_0^{1/3})$ as well.

We start with a standard result on product trees.
A \textit{product tree} of a sequence of integers $x_1, \dots, x_s$ is a binary tree that has as leaves the values $x_1, \dots, x_s$, and
the non-leaf nodes are recursively defined as the product of the values of their two children.

\begin{prop}
\label{prop:product_tree}
    Given $s$ integers $x_1, \dots, x_s$, define $P = \prod_{i=1}^s x_i$. We can compute the product tree of $x_1, \dots, x_s$ in $\tbigo(\log(P)\log(s))$.
\end{prop}
\begin{proof}
    This is Proposition 2.4.1 in \cite{harvey2026counting}.
\end{proof}

The next tree method plays an important role in our factoring method.
It is reminiscent of fast multipoint evaluation methods, see for example Algorithm 10.7 from \cite{gerhard2013modern}.
However, the only reference we could find in this exact form was in the context of primality proving, see Section 6.4 of \cite{mihailescu1997cyclotomy}.
We will use it in our main integer factorization algorithm, and in Section \ref{s:other_applications} we will touch on a few more applications of this tree method as well.

\begin{theorem}
\label{thm:mihailescu_tree}
    Suppose we are given $s$ integers $x_1, \dots, x_s > 1$. Let $P = \prod_{i=1}^s x_i$. Suppose furthermore that $n$ is an integer and $\alpha$ is an element mod $n$.
    Then we can compute all $\alpha^{\frac{P}{x_i}} \bmod n$ in $\tbigo(\log(P) \log(n))$.
\end{theorem}
\begin{proof}
    We can assume that the number of inputs $s$ is a power of $2$. If not, then we can append as many ones to the input until $s$ becomes a power of $2$. This will only increase $s$ by a constant factor.
    We start by building the product tree from Proposition \ref{prop:product_tree}.
    We call this tree $\mathbf{T}$.
    This is what the tree looks like for $s=8$.

    \begin{center}
    \begin{forest}
    for tree={
        draw=none,
        align=center,
        edge={-}
    }
    [$P \equal x_1x_2x_3x_4x_5x_6x_7x_8$
        [$x_1x_2x_3x_4$
            [$x_1x_2$
                [$x_1$]
                [$x_2$]
            ]
            [$x_3x_4$
                [$x_3$]
                [$x_4$]
            ]
        ]
        [$x_5x_6x_7x_8$
            [$x_5x_6$
                [$x_5$]
                [$x_6$]
            ]
            [$x_7x_8$
                [$x_7$]
                [$x_8$]
            ]
        ]
    ]
    \end{forest}
    \end{center}
    
    The value tree $\mathbf{V}$ is constructed as follows. Let $l$ denote the level of tree, where $l = 0$ is at the top of the tree. Then $\mathbf{V}[l,j]$ will denote the $j$-th entry (where $j = 0$ is all the way on the left) on the $l$-th level.
    At the top, we have $\mathbf{V}[0,0] = \alpha^{P/P} = \alpha$.
    We now compute the rest of the tree from top to bottom using:
    \[ \mathbf{V}[l,j] = \mathbf{V}[l-1, \lfloor j/2 \rfloor]^{\mathbf{T}[l, j + (-1)^j]} \bmod n. \]
    In human language, this means that to compute $\mathbf{V}[l,j]$, we take the parent of $\mathbf{V}[l,j]$ and raise it to the power of the sibling of $\mathbf{T}[l,j]$. The sibling of a node is defined as the other child of the parent node.
    Below is what $\mathbf{V}$ looks like for $s=8$.
    All computations in the tree below are done modulo $n$.

    \begin{center}
    \begin{forest}
    for tree={
        draw=none,
        align=center,
        edge={-}
    }
    [$\alpha^{P/P}$
        [$\alpha^{P/(x_1x_2x_3x_4)}$
            [$\alpha^{P/(x_1x_2)}$
                [$\alpha^{P/x_1}$]
                [$\alpha^{P/x_2}$]
            ]
            [$\alpha^{P/(x_3x_4)}$
                [$\alpha^{P/x_3}$]
                [$\alpha^{P/x_4}$]
            ]
        ]
        [$\alpha^{P/(x_5x_6x_7x_8)}$
            [$\alpha^{P/(x_5x_6)}$
                [$\alpha^{P/x_5}$]
                [$\alpha^{P/x_6}$]
            ]
            [$\alpha^{P/(x_7x_8)}$
                [$\alpha^{P/x_7}$]
                [$\alpha^{P/x_8}$]
            ]
        ]
    ]
    \end{forest}
    \end{center}
    
    We see that the leaves consist exactly of the $\alpha^{\frac{P}{x_i}} \bmod n$ that we are looking for.
    Using induction, one can show that $\mathbf{V}[l,j] = \alpha^{P/\mathbf{T}[l,j]}$ for all $l,j$.
    In each level of $\mathbf{V}$, we have to do $\bigo(\log(P))$ multiplications modulo $n$.
    Hence each level takes $\tbigo(\log(P) \log(n))$ time.
    Note that even when we enlarge $s$ to be a power of 2, we still have $P > 2^{s/2}$, hence $s \in \bigo(\log(P))$.
    There are $\log(s) \in \bigo(\log(\log(P)))$ levels, thus the total cost of computing $\mathbf{V}$ is also $\tbigo(\log(P)\log(n))$.
    Computing the first tree $\mathbf{T}$ takes $\tbigo(\log(P))$ time. Hence, the result follows.
\end{proof}

\begin{cor}
\label{cor:all_alpha_powers}
    Let $n=pq$ and $q_0$ be integers with $q_0 \ge \sqrt{n}$ and let $\alpha$ be an element modulo $n$. Define $I = \primes \cap [q_0^{1/3}, 2q_0^{1/3}]$ and let $P$ be the product of all elements of $I$.
    Then all $\alpha^{\frac{P^2}{m^2}} \bmod n$ for all $m \in I$ can be computed in $\tbigo(q_0^{1/3})$.
\end{cor}
\begin{proof}
    Take $\{ x_1, \dots, x_s \} = \{ m^2 : m \in I \}$.
    We saw that $\log(P) \in \tbigo(q_0^{1/3})$, so $\log(P^2) \in \tbigo(q_0^{1/3})$ as well.
    Hence, Theorem \ref{thm:mihailescu_tree} gives us an algorithm to compute all $\alpha^{\frac{P^2}{m^2}} \bmod n$ in 
    \[ \tbigo(q_0^{1/3} \log(n))
    = \tbigo(q_0^{1/3}). \qedhere \]
\end{proof}

This means that all values on both sides of \eqref{eqn:alpha_match2} can be computed in $\tbigo(q_0^{1/3})$.
Finding a match can also be done in $\tbigo(q_0^{1/3})$, using the algorithm that is described in Proposition \ref{prop:bsgs_mod_primes}.
We will expand on this in Section \ref{s:complete_algorithm}.

\section{Constructing elements of large order in $(\Z/n\Z)^*$}
\label{s:large_order}

For solving equation \eqref{eqn:alpha_match2}, we will require $\alpha \bmod n$ such that $\ord_n(\alpha) \geq (a+b)q_0^{1/3}$ and $\gcd(\ord_n(\alpha), P) = 1$ both hold.
This guarantees that for each element on the left-hand side of \eqref{eqn:alpha_match2}, there is at most one match on the right-hand side.
In practice, taking $\alpha = 2$ will almost always work. However, proving that we can always find an $\alpha$ deterministically in $\tbigo(q_0^{1/3})$ takes some more work.

We will make use of the large order algorithm from \cite[Theorem 1.1]{harvey2026deterministic} as a starting point.

\begin{prop}
\label{prop:HH_large_order}
    Let $n \geq 3$ and $D<n-1$ be positive integers.
    There is a deterministic algorithm that either finds a factor of $n$, or an element $\alpha \bmod n$ such that $\ord_n(\alpha) > D$, and runs in $\tbigo(\sqrt{D} \log(n))$.
\end{prop}

We will now describe a new algorithm that either finds a factor of $n$, or finds an element $\alpha \bmod n$ that has the required properties described above.
One step in this algorithm is finding the exact order of an element modulo $n$, given a multiple $M$ of its order, together with the prime factorization of $M$.
Here the method from Theorem \ref{thm:mihailescu_tree} already proves useful.

\begin{prop}
\label{prop:fast_exact_order}
    Let $n$ be an integer and $\alpha \in (\Z/n\Z)^*$. Suppose we are given an integer $M>0$ such that $\ord_n(\alpha) \mid M$ and the prime factorization of $M = \prod_{i = 1}^s p_i^{e_i}$ is known.
    Then there is an algorithm that computes $\ord_n(\alpha)$ in $\tbigo(\log(M)\log(n))$.
\end{prop}

\begin{proof}
    We apply Theorem \ref{thm:mihailescu_tree} to the prime power factors of $M$ as inputs, that is, $x_i = p_i^{e_i}$.
    Then $P = M$.
    This tree gives us all $\alpha_i = \alpha^{M/p_i^{e_i}} \bmod n$ in $\tbigo(\log(M)\log(n))$ time.
    Fix a value of $i$, then finding the smallest $j_i$ such that $\alpha_i^{p_i^{j_i}} = 1 \bmod n$ takes at most $\bigo(\log(p_i^{e_i}))$ multiplications mod $n$.
    Hence, doing this for all $i$ takes at most
    \[ \tbigo \left( \sum_{i=1}^s \log(p_i^{e_i}) \log(n) \right) = \tbigo(\log(M)\log(n)). \]
    Then $\ord_n(\alpha) = \prod_{i=1}^s p_i^{j_i}$, and the total number of steps of the algorithm is bounded by $\tbigo(\log(M)\log(n))$.
\end{proof}

Note that this is much better than the naive way, where one computes each power $\alpha_i = \alpha^{M/p_i^{e_i}} \bmod n$ separately.
That would take $\tbigo(\log(M)^2\log(n))$ time in the worst case when $M$ has many divisors.

\begin{algorithm}[t]  
\caption{Finding $\alpha$ for equation \eqref{eqn:alpha_match2}}
\label{alg:construct_alpha}
\begin{algorithmic}[1]
\Function{ConstructAlpha}{$n,D,P$}
    \State Run the algorithm from Proposition \ref{prop:HH_large_order} with $n$ and $D$ as inputs
    \If{a factor $d$ of $n$ is found}
        \State \Return{$d$}
    \Else
        \State Let $\beta \in (\Z/n\Z)^*$ be the output
    \EndIf
    \State Compute $\alpha=\beta^{P^{\lfloor \log_2 n\rfloor}} \bmod n$
    \State Use Lemma \ref{lem:bsgs} to search for $\ord_n(\alpha)$ up to $D$
    \If{$\ord_n(\alpha)$ is found}
        \State Compute the prime factorization of $m:=\ord_n(\alpha)$
        \State Compute $\ord_n(\beta)$, using Proposition \ref{prop:fast_exact_order} with $M = m \cdot P^{\lfloor \log_2 n\rfloor}$
        \For{primes $r \mid \ord_n(\beta)$}
            \State Compute $d_r = \gcd(\beta^{\ord_n(\beta)/r} - 1, n)$
            \If{$1 < d_r < n$}
                \State \Return{$d_r$}
            \EndIf
        \EndFor
        \State Use Proposition \ref{prop:factor_using_residue} with $r = 1$ and $s = \ord_n(\beta)$ to find a factor $d | n$
        \State \Return{$d$}
    \EndIf
    \State \Return{$\alpha$}
\EndFunction
\end{algorithmic}
\end{algorithm}

\begin{theorem}
\label{thm:construct_alpha}
    Let $n, D, P$ be positive integers such that $n$ is composite, $n^{1/6} \leq D < n-1$, $\log(P) \in \tbigo(D^{1/2})$ and the prime factorization of $P$ is known. Then Algorithm \ref{alg:construct_alpha} runs in $\tbigo(D^{1/2})$ time and either outputs a nontrivial factor of $n$ or an element $\alpha$ with $\ord_n(\alpha) > D$ and $\gcd(\ord_n(\alpha), P) = 1$.
\end{theorem}

\begin{proof}
    Let us first look at the correctness of the algorithm.
    If in line 6 we get an element $\beta$ instead of a factor of $n$, then we know that $\ord_n(\beta) > D$. Assume we also have $\ord_n(\alpha) > D$ for the element $\alpha$ computed in line 8. Then $\ord_n(\alpha)$ will not be found in line 9, and the if-block starting in line 10 will be skipped. Furthermore, each prime factor of $P$ can occur at most $\lfloor \log_2(n) \rfloor$ times in $\ord_n(\beta)$.
    Therefore, $\alpha=\beta^{P^{\lfloor \log_2 n\rfloor}} \bmod n$ has the property that $\gcd(\ord_n(\alpha), P) = 1$.
    Thus, the element returned in line 22 satisfies all the required properties.

    Assume now that $\ord_n(\alpha) \leq D$. Then $m=\ord_n(\alpha)$ will be found in line 9. 
    It easily follows that
    \[ \ord_n(\beta) \mid m \cdot P^{\lfloor \log_2 n\rfloor} = M. \]
    We know the complete prime factorization of $M$ in line 12, hence Proposition \ref{prop:fast_exact_order} computes $\ord_n(\beta)$ exactly, and we also obtain its prime factors. 
    If we never find a factor of $n$ in line 15, then Lemma \ref{lem:porder} implies that
    $ \ord_n(\beta)=\ord_p(\beta) $
    for every prime $p$ that divides $n$. We conclude that the requirements of Proposition \ref{prop:factor_using_residue} in line 19 are satisfied, and we will factor $n$.

    Let us now look at the time complexity of the algorithm.
    Line 2 takes $\tbigo(D^{1/2})$ time according to Proposition \ref{prop:HH_large_order}.
    Line 8 takes $\tbigo(D^{1/2})$ time, because 
    \[
    \log(P^{\lfloor \log_2 n\rfloor}) \in \tbigo(D^{1/2}).
    \]
    Line 9 also takes $\tbigo(D^{1/2})$ time according to Lemma \ref{lem:bsgs}.
    The prime factorization of $m<D$ in line 11 can be found via trial division in $\tbigo(D^{1/2})$ time.
    Line 12 takes $\tbigo(D^{1/2})$ time, because $\log(M) \in \tbigo(D^{1/2})$.
    The for-loop of line 13 takes polynomial time in $\log(n)$, since $\ord_n(\beta) \in \bigo(n)$.
    As a consequence of
    \[
    s = \ord_n(\beta) > D \geq n^{1/6},
    \]
    Proposition \ref{prop:factor_using_residue} implies that line 19 takes 
    $
    \tbigo(n^{1/4-1/6}) = \tbigo(n^{1/12}) \subseteq \tbigo(D^{1/2})
    $
    time. Thus, the runtime of the complete algorithm is bounded by $\tbigo(D^{1/2})$. 
\end{proof}

\begin{rem}
Theorem \ref{thm:construct_alpha} is a direct generalization of Theorem 1.1 in \cite{oznovich2026order}. There, the result was proved with the same runtime complexity and lower bound $D$ for the multiplicative order, but without the possibility to constrain the output to $\gcd(\ord_n(\alpha), P) = 1$.
\end{rem}

\section{Complete algorithm}
\label{s:complete_algorithm}

In the main algorithm, we loop over the values $a,b$ and $q_0$. To improve readability, we first describe the inner loop of these iterations, assuming that the inputs $n,a,b$ and $q_0$ are given.

\begin{algorithm}[!htbp]  
\caption{Factoring semiprimes inner loop}
\label{alg:main_algorithm_inner}
\begin{algorithmic}[1]
\Function{Factor}{$n,a,b,q_0$}
    \State Compute all numbers in $I:=\primes \cap [q_0^{1/3}, 2q_0^{1/3}]$
    \State For $m\in I$, find all $(m,c_m)$ with $c_m^2 = 4abn \bmod m^2$ using Corollary \ref{cor:find_all_tuples}
    \State Compute $P = \prod_{m\in I} m$
    \State Use Theorem \ref{thm:construct_alpha} with $D = \lceil (a+b) q_0^{2/3} \rceil$ and $P$
    \If{a factor of $n$ is found}
        \State \Return{$p,q$}
    \Else
        \State Let $\alpha \in (\Z/n\Z)^*$ be the output
    \EndIf
    
    \State Use Corollary \ref{cor:all_alpha_powers} to compute $\alpha^{\frac{P^2}{m^2}} \bmod n$ for all $m \in I$
    \For{all tuples $(m,c_m)$}
        \State Compute $\alpha^{\frac{P^2}{m^2}(a+bn - c_m)} \bmod n$  \Comment{giant-steps}
    \EndFor
    \State Compute $\alpha^{P^2} \bmod n$
    \For{$k \in \{0, \dots, \lceil (a+b)q_0^{1/3} \rceil \}$}
        \State Compute $\alpha^{k P^2} \bmod n$  \Comment{baby-steps}
        \State Compute $d = \gcd(\alpha^{k P^2} - 1, n)$
        \If{$1 < d < n$}
            \State \Return{$p,q$}
        \EndIf
    \EndFor
    
    \State Apply Proposition \ref{prop:bsgs_mod_n} to the giant-steps and baby-steps
    \State Let $S=\{(m,c_m,k)\}$ denote the set of found matches modulo $n$
    \For{$(m,c_m,k) \in S$}
        \State Compute $t = c_m + km^2$
        \State Use Lemma \ref{lem:lehman_factoring} to determine if $t = ap + bq$
        \If{$t = ap + bq$}
            \State \Return{$p,q$}
        \EndIf
        \State Remove $\alpha^{\frac{P^2}{m^2}(a+bn - c_m)} \bmod n$ from the giant-steps
    \EndFor
    
    \State Apply Proposition \ref{prop:bsgs_mod_primes} to the remaining giant-steps and baby-steps
    \If{a solution is found}
        \State \Return{$p,q$}
    \EndIf
    \State \Return{``no factors found"}
\EndFunction
\end{algorithmic}
\end{algorithm}

\begin{prop}
\label{prop:main_algorithm_inner}
    Let $n,a,b,q_0$ be positive integers where $n = pq$ is a semiprime with $p<q$, and $q_0 \geq \sqrt{n}$, and $\gcd(ab,n) = 1$, and $a,b \in \bigo(\poly(\log(n)))$.
    Then Algorithm \ref{alg:main_algorithm_inner} runs in $\tbigo(q_0^{1/3})$ time.
    Furthermore, if $q_0 \geq q$ and $ap-bq$ has a divisor in $\primes \cap [q_0^{1/3}, 2q_0^{1/3}]$, then the factorization of $n$ will be found.
\end{prop}

\begin{proof}
    Let us first assume that $q_0 \geq q$ and that $ap-bq$ has a divisor in the interval $I = \primes \cap [q_0^{1/3}, 2q_0^{1/3}]$. We will show that we can factor $n$ in this case.
    In line 5 we invoke Theorem \ref{thm:construct_alpha}, and note that its assumptions $n-1 > D > q^{2/3} > n^{1/6}$ and $\log(P) \in \tbigo(q^{1/3})\subseteq \tbigo(D^{1/2})$ are both satisfied. This either gives us the factorization of $n$, or an element $\alpha \bmod n$ with $\ord_n(\alpha) > (a+b)q_0^{2/3}$ and $\gcd(\ord_n(\alpha), P) = 1$.
    In Section \ref{s:outline}, we saw that there then exists a solution $(m,c_m,k)$ of \eqref{eqn:ap+bq}, i.e.
    \[ ap+bq = c_m + k m^2, \]
    with $0 \leq k \leq (a+b)q_0^{1/3}$.
    We also saw that this implies a solution of \eqref{eqn:alpha_match2} modulo $p$.
    However, it is possible that the same solution $(m,c_m,k)$ also holds for \eqref{eqn:alpha_match2} modulo $q$\footnote{This is definitely not guaranteed, as the $a+bn$ term in \eqref{eqn:alpha_match2} would be replaced with $an+b$ when viewed modulo $q$. This also shows that if $a=b=1$, then a solution mod $p$ does imply a solution mod $q$.}.
    Suppose this is the case, then $(m,c_m,k)$ will be among the solutions found in line 23. Note that
    \[ \ord_n(\alpha^{P^2}) = \ord_n(\alpha) > \lceil (a+b) q_0^{2/3} \rceil > \lceil (a+b) q_0^{1/3} \rceil. \]
    This implies that lines 18 to 21 either factor $n$ or they show that $\ord_p(\alpha^{P^2}) > \lceil (a+b) q_0^{1/3} \rceil$.
    Furthermore, all the baby-steps $\alpha^{kP^2} \bmod n$ are pairwise distinct. As a result, the requirements of Proposition \ref{prop:bsgs_mod_n} are satisfied.
    In the loop starting in line 25, we then check if one of the solutions found in line 23 gives us $ap+bq$.
    If we do not find $ap+bq$ that way, then the corresponding solution $(m,c_m,k)$ of \eqref{eqn:alpha_match2} only holds modulo $p$, and is not an element of $S$. In line 31, we therefore remove the giant-steps that have been found to be equal to one of the baby-steps modulo $n$.
    We do not throw away the giant step related to the solution $(m,c_m,k)$ of \eqref{eqn:alpha_match2}, because if $(m,c_m,k_2) \in S$ for some $k_2 \neq k$, then $\alpha^{kP^2} = \alpha^{k_2P^2} \bmod p$, which contradicts $\ord_p(\alpha^{P^2}) > \lceil (a+b) q_0^{1/3} \rceil$.
    We conclude that the requirements for the application of Proposition \ref{prop:bsgs_mod_primes} in line 33 are satisfied, and that the factors will be found.

    Now let us look at the complexity of the algorithm.
    Here we do not necessarily have that $q_0 \geq q$ nor that $ap-bq$ has a divisor in $I$.
    Line 2 takes $\tbigo(q_0^{1/3})$ time using the sieve of Eratosthenes \cite{harvey2026faster}.
    Line 3 takes $\tbigo(q_0^{1/3})$ time according to Corollary \ref{cor:find_all_tuples}.
    Line 4 takes $\tbigo(q_0^{1/3})$ time according to Proposition \ref{prop:product_tree}.
    Line 5 takes $\tbigo(q_0^{1/3})$ time according to Theorem \ref{thm:construct_alpha}, because $a,b$ are polynomial in $\log(n)$.
    Line 11 takes $\tbigo(q_0^{1/3})$ time according to Corollary \ref{cor:all_alpha_powers}.
    Line 13 takes polynomial time per tuple $(m, c_m)$, because we already have $\alpha^{\frac{P^2}{m^2}} \bmod n$ and $a + bn - c_m \in \bigo(n)$. Hence, the for-loop of line 12 takes $\tbigo(q_0^{1/3})$ time in total.
    Line 15 only takes polynomial time if we start from some $\alpha^{\frac{P^2}{m^2}}$ from line 11.
    Lines 17 and 18 takes polynomial time per $k$, so $\tbigo(q_0^{1/3})$ for all $k$ combined.
    In line 23, we have two lists containing the baby-steps and the giant-steps that are both of length $\tbigo(q_0^{1/3})$, and the integers they contain are of size $\bigo(n)$. Hence, Proposition \ref{prop:bsgs_mod_n} will allow us to find the matches modulo $n$ in $\tbigo(q_0^{1/3})$ time.
    The for-loop starting in line 25 takes polynomial time per solution in $S$ according to Lemma \ref{lem:lehman_factoring}.
    Since all the baby-steps $\alpha^{kP^2} \bmod n$ are pairwise distinct, we know that $|S| \in \tbigo(q_0^{1/3})$, so the overall cost is also bounded by $\tbigo(q_0^{1/3})$.
    Finally, line 33 takes $\tbigo(q_0^{1/3})$ time according to Proposition \ref{prop:bsgs_mod_primes}. We conclude that the total runtime of Algorithm \ref{alg:main_algorithm_inner} is bounded by $\tbigo(q_0^{1/3})$. 
\end{proof}

\begin{algorithm}[!htbp]  
\caption{Factoring semiprimes outer loop}
\label{alg:main_algorithm_outer}
\begin{algorithmic}[1]
\Function{Main}{$n$}
    \For{$s \in \{2,3,\dots \}$}  \Comment{$s = a+b$}
        \State $q_0 = \lceil \sqrt{n} \rceil$
        \While{$q_0 < n$}
            \For{$a \in \{1, \dots, s-1 \}$}
                \State $b = s - a$
                \If{$\gcd(a,b) > 1$}
                    \State \textbf{continue}
                \EndIf
                \If{$\gcd(a,n) > 1$ or $\gcd(b,n) > 1$}
                    \State \Return{$p,q$}
                \EndIf
                \State Run Algorithm \ref{alg:main_algorithm_inner} with inputs $n,a,b,q_0$
                \If{a factor of $n$ is found}
                    \State \Return{$p,q$}
                \EndIf
            \EndFor
        \State Update $q_0 = 2q_0$
        \EndWhile
    \EndFor
\EndFunction
\end{algorithmic}
\end{algorithm}

Now we add the iterations over $a,b$ and $q_0$.
We iterate over the pairs $a,b$ in a way such that the pairs with the smallest value of $s = a+b$ are tried first.

\begin{proof}[Proof of Theorem \ref{thm:main_result}]
    We will prove that Algorithm \ref{alg:main_algorithm_outer} satisfies the requirements of the theorem.
    First we show that there are only a polynomial number of values $q_0,a,b$ that Algorithm \ref{alg:main_algorithm_outer} loops over. The number of values $q_0$ we try for each $s$ is at most $\lceil \log_2(\sqrt{n}) \rceil$.
    Furthermore, Conjecture \ref{conjecture} implies that the algorithm terminates for some $s\leq 2\log(n)^{c}$, where $c$ is an absolute constant. Hence, the total number of considered pairs $(a,b)$ is at most $2\log (n)^{2c}$.
    Note that the first time that the condition in line 10 holds (if it ever does), it always gives a non-trivial factor of $n$.
    It follows from Proposition \ref{prop:main_algorithm_inner} that we will factor $n$ once we get to a value of $q_0$ with $q_0 \geq q$.
    Furthermore, Proposition \ref{prop:main_algorithm_inner} also implies that running Algorithm \ref{alg:main_algorithm_inner} for all the values of $a,b,q_0$ that are tried is bounded by $\tbigo(q^{1/3})$.
    Hence, the total runtime of Algorithm \ref{alg:main_algorithm_outer} is bounded by $\tbigo(q^{1/3})$.
\end{proof}

\section{Conjecture \ref{conjecture} and implementation}
\label{s:bounds_on_a_b}
In the proof of Theorem \ref{thm:main_result}, we rely on Conjecture \ref{conjecture} to get polynomial bounds on $a,b$.
Since this is the only part of the algorithm that makes it conditional, it is of great interest to study the problem further.

\subsection{Related results}
The distribution of integers with a divisor in a given interval has been studied previously, for example by Ford (\cite{ford2008distribution}). The paper contains results for the order of magnitude of $H(x,y,z)$, the number of integers $n\leq x$ having a divisor in $(y,z]$, for all $x$, $y$ and $z$. For $y\leq \sqrt{x}$, $z\geq y+1$ and $x/\log^{10} z\leq \Delta\leq x$, Theorem 2 provides
\[
H(x,y,z)-H(x-\Delta,y,z)\asymp\frac{\Delta}{x}H(x,y,z).
\]
Together with other results in the paper, this appears interesting in the context of proving our conjecture. However, the lower bound on $\Delta$ is too large, and the statement only concerns consecutive integers instead of arithmetic progressions.
We are interested in the latter, because we can for example fix $a=1$ and let $b$ run in $ap - bq$.
Proposition 2.1 in \cite{ford2005maximal} does look at arithmetic progressions, but the bound on the modulus is far too small and the result is an upper bound instead of a lower bound.

Perhaps the following approach is more promising, as it turns the problem into a question modulo $q$ instead of modulo $m$.
If we consider $a$ small and fixed, then we are looking for some $m \leq q^{1/3+\varepsilon}$ and $k \leq q^{2/3+\varepsilon}$ such that
\[ ap \equiv km \bmod q. \]
If we find such values, then $b = (ap - km)/q$ will be small, which is what we need.
There is a long-standing conjecture for modular hyperbolas of this form, stating that there always are solutions $m$ and $k$ if both bounds are replaced by $q^{1/2+\varepsilon}$ \cite[Section 3.1]{shparlinski2012modular}.
We have different bounds for $m$ and $k$, but they amount to a total search area of essentially the same size $q^{1+2\varepsilon}$. It seems that the currently best result has the bound $km \in \bigo(q^{3/2})$ \cite[Theorem 13]{shparlinski2012modular}, which is not useful for us. In any case, this observation allows to transform our conjecture into a variant of a well-known unsolved problem.
We do have a bit more freedom in our setting though, since we can also let $a$ run over some small interval instead of considering it completely fixed.

\subsection{Heuristic argument}
\label{ss:heuristic_argument}

In this subsection we will work under the heuristic assumption that the prime factorizations of $ap - bq$ behave randomly and independently when we vary $a,b$.
Under this assumption, we provide a probabilistic result that supports the claim in Conjecture \ref{conjecture}. It is based on the following lemma.

\begin{lemma}
\label{lem:success_prob_primes}
Let $x\in\N$ and $\varepsilon=\varepsilon(x)$ with $0<\varepsilon <1/9$ and $\varepsilon \log x \geq c$
for some fixed constant $c>0$, and define
$
I= \primes \cap [x^{1/3}, x^{1/3+\varepsilon}].
$
Let $n\in \bigo(x)$ be chosen uniformly at random from an interval of $\Theta(x)$ consecutive integers. Then the probability $P$ that $n$ has at least one prime factor in $I$ satisfies
\[
P\geq \log(1+3\varepsilon) - \frac{1}{2}\log^2(1+3\varepsilon) +o(\varepsilon).
\]
In particular, for all sufficiently large $x$, it holds that $P\geq \varepsilon$.
\end{lemma}

\begin{proof}
    We prove the lower bound for $P$ via the inclusion-exclusion principle. Let $r$ be any prime in $I$. Since $n$ is chosen uniformly at random from an interval of $L\in\Theta(x)$ consecutive integers, this interval contains $L/r+\bigo(1)$ multiples of $r$. Therefore, the probability that  $r$ divides $n$ is 
    $
    1/r+\bigo(1/L)=1/r+\bigo(1/x).
    $
    Similarly, the probability that two distinct primes $r$ and $s$ both divide $n$ is 
    $
    1/rs+\bigo(1/x). 
    $ 
    Since $|I|\leq x^{1/3+\varepsilon}\leq x^{4/9}$ and $\varepsilon\log x\geq c$, the total contribution of these error terms is 
    \[ 
    \bigo\left(\frac{|I|+|I|^2}{x}\right) =\bigo(x^{-1/9})=o(\varepsilon).
    \] 
    Applying the inclusion-exclusion principle up to second-order terms, and noting that the third-order terms are non-negative, we obtain
    \[ 
    P \geq \sum_{r\in I} \frac{1}{r} - \sum_{\substack{r,s\in I \\ r<s}} \frac{1}{rs} +o(\varepsilon). 
    \]
    For the first sum, Mertens' second theorem (\cite[Theorem 5]{rosser1962approximate}) implies that
    \begin{align*}
    \sum_{r\in I} \frac{1}{r}=\sum_{\substack{x^{1/3}\leq r\leq x^{1/3+\varepsilon} \\ r \text{ prime}}} \frac{1}{r} &= \log\log x^{1/3+\varepsilon} - \log\log x^{1/3}+o(1/\log x)\\
    &=\log\left(\frac{1/3+\varepsilon}{1/3}\right)+o(\varepsilon)=\log(1+3\varepsilon)+o(\varepsilon).
    \end{align*}
    For the second sum, consider
    \[
    \left(\sum_{r\in I} \frac{1}{r}\right)^2  = \sum_{r\in I}\frac{1}{r^2} + 2\sum_{\substack{r,s\in I \\ r< s}} \frac{1}{rs} = 2\sum_{\substack{r,s\in I \\ r< s}} \frac{1}{rs} +o(\varepsilon).
    \]
    Using $\varepsilon<1/9$ and $y-y^2/2\leq \log(1+y)\leq y$ for all $y\geq 0$, we therefore get
    \[
    P \geq \log(1+3\varepsilon) - \frac{1}{2}\log^2(1+3\varepsilon) +o(\varepsilon)\geq 3\varepsilon - 9\varepsilon^2 +o(\varepsilon).
    \]
    For sufficiently large $x$, it easily follows that $P\geq \varepsilon$.
\end{proof}

For our algorithm to succeed, we need $a,b$ such that $x := |ap-bq|$ has a divisor of size around $x^{1/3}$. Conjecture \ref{conjecture} considers an interval $I$ of length $\Theta(x^{1/3})$. By setting $\varepsilon=2/(3\log_2 x)$ in Lemma \ref{lem:success_prob_primes}, we observe that we then only need to choose $\bigo(\poly(\log x))$ different pairs $(a,b)$ before we succeed with high probability, which aligns with the conjecture. 
If we consider constant $\varepsilon$ instead, we have a constant success probability, and thus only need to choose $\bigo_{\varepsilon}(1)$ different $(a,b)$ before succeeding with high probability. In any case, our estimate of $P\geq \varepsilon$ is very rough. The last inequality in the proof shows that the lower bound for the probability is actually closer to $3\varepsilon$ than to $\varepsilon$.

\subsection{Numerical experiments}
\label{s:numerical_support}
Our experiments investigate Conjecture \ref{conjecture} with regards to the number of required pairs $(a,b)$ such that one of the linear combinations $ap-bq$ has a prime divisor in the interval $[(2q)^{1/3}, 2q^{1/3}]$. For the bit sizes $\ell=40, 80, 160, 200, 240$, we consider samples of $100$ random balanced semiprimes $n=pq$ with $\ell$ bits. For each $n$, we go through candidate pairs $(a,b)$ with increasing sizes of $a$ and $b$ until we succeed, just like in the Steps 4-6 in Algorithm \ref{alg:main_algorithm_outer}, and consider the corresponding $s=s(n)$ such that $a+b=s$. We record the worst case bound $\max s$ over all $n$ in the sample, the average $\operatorname{avg} s$ over all $n$ in the sample, and the average number $K$ of pairs $(a,b)$ we need to check until succeeding. In addition, we also calculate the expected number of pairs $(a,b)$ based on Lemma \ref{lem:success_prob_primes}. Given the length of our interval, we set $\varepsilon=2/(3\log_2 x)$, where $\log_2(x)$ is simply the bit-size $\ell/2$ of the prime factors of $n$. Considering the discussion after Lemma \ref{lem:success_prob_primes}, we assume $P=3\varepsilon=4/\ell$ for the success probability. The number of tested pairs until the first success follows a geometric distribution, and its expected value is $\mathbb{E}[K]=1/P=\ell/4$. 
\begin{table}[htbp] 
\centering 
\caption{Experimental check of Conjecture \ref{conjecture} and Lemma \ref{lem:success_prob_primes}} 
\label{tab:conjecture} 
\renewcommand{\arraystretch}{1.15} 
\setlength{\tabcolsep}{9pt} 
\begin{tabular}{rrrrr} 
\toprule $\ell$ & $\max s$ & $\operatorname{avg} s$ & $\operatorname{avg} K$ & $\mathbb{E}[K]$ \\ 
\midrule 
40 & 13 & 5.53 & 10.93 & 10 \\ 
80 & 19 & 7.77 & 21.84 & 20 \\ 
160 & 23 & 10.52 & 40.68 & 40 \\ 
200 & 28 & 12.18 & 54.81 & 50 \\ 
240 & 31 & 12.47 & 61.67 & 60 \\ 
\bottomrule 
\end{tabular} 
\end{table}

Table \ref{tab:conjecture} shows that the worst case upper bound $\max s$ for $a+b$ grows with $\ell$ in each of the considered samples. However, this growth is well-aligned with both Conjecture \ref{conjecture} and the statement in Lemma \ref{lem:success_prob_primes}. In addition, the average number $K$ of pairs we need to check until we succeed in the experiments matches the expected number $\mathbb{E}[K]$ of pairs for $P=3\varepsilon$ remarkably well. This numerical experiment thus provides empirical support for both Conjecture \ref{conjecture} and the heuristic argument based on Lemma \ref{lem:success_prob_primes}.

Table \ref{tab:timings_main_alg} records the timings of our basic implementation of Algorithm \ref{alg:main_algorithm_outer}. We again generated 100 balanced semiprimes $n$ for each bit size $\ell$. All the timings $t$ are reported in seconds. The experiments below were run on a single core of an Intel Core Ultra 5 236V CPU.

\begin{table}[htbp] 
\centering 
\caption{Timings of Algorithm \ref{alg:main_algorithm_outer}} 
\label{tab:timings_main_alg} 
\renewcommand{\arraystretch}{1.15} 
\setlength{\tabcolsep}{9pt} 
\begin{tabular}{rrrr} 
\toprule $\ell$ & $\operatorname{avg} t$ & $\min t$ & $\max t$ \\
\midrule 
60 & 0.07 & 0.00 & 0.59 \\
70 & 0.43 & 0.02 & 2.89 \\
80 & 2.04 & 0.09 & 11.40 \\
90 & 8.31 & 0.29 & 73.63 \\
100 & 31.20 & 1.13 & 140.11 \\
\bottomrule 
\end{tabular} 
\end{table}

If one assumes that $\operatorname{avg} t$ is of the form $c_1 2^{c_2 \ell}$ for certain constants $c_1,c_2$, then the timings for $\ell = 90,100$ give $c_2 \approx 0.1909$.
The fact that this is slightly larger than $1/6$ could be explained by the polynomial factors in the complexity that we omitted here.

\vspace{12pt}
\noindent
\textbf{Implementation.} The implementation and the experiments can be found here: \url{https://github.com/erik-math/exponent_1_6_factorization}

\section{Small prime difference $q-p$}
\label{s:unbalanced_case}
There is an extreme version of the balanced case that has mostly been studied in the context of RSA cryptanalysis. It is well known that the RSA cryptosystem is insecure if the prime factors $p$ and $q$ of the modulus $n$ are too close together. Define a measure for how close the prime factors of $n$ are, namely
\[
\Lambda:=\frac{(p-q)^2}{4\sqrt{n}}.
\]
Then the standard Fermat factorization runs in $\bigo(\Lambda \cdot \poly (\log n))$ \cite[Section 4]{hittmeirsubsetsum}. Applying the BSGS technique to find the solution $p+q$ of the discrete logarithm problem $\alpha^{x}\equiv \alpha^{n+1}\bmod n$, one can improve this to $\bigo(\Lambda^{1/2} \cdot \poly (\log n))$ \cite{hittmeir2026private}.
Both the standard Fermat approach and the BSGS approach are deterministic, and both can be further refined by the hyperbolic sieve (see \cite[Sections 3 and 4]{hittmeirsubsetsum}) to get a sub-exponential factor speed-up. To our knowledge, the currently fastest unconditional runtime for factoring semiprimes $n$ in terms of $\Lambda$ is
	\[
    	\bigo\left(\Lambda^{1/2}\cdot \exp\left(-\tfrac{C}{2}\log \Lambda/\log\log \Lambda\right)\cdot \poly (\log n)\right)
	\]
with $C:=(1+o(1))\log 2$, and can be found in Corollary 6.3 in \cite{hittmeir2026private}. 

Let $\varepsilon>0$ be fixed and $I:= [\Lambda^{1/3}, \Lambda^{1/3+\varepsilon}]$. We sketch an algorithm that factors a large number of semiprimes $n=pq$ in time
$
\bigo(\Lambda^{1/3+\varepsilon+o(1)}\cdot \poly (\log n)).
$
Our core assumption on $n$ is that $q-p$ has a divisor\footnote{Note that we also allow composite divisors here. However, if $q-p$ does not have such a divisor, then we are out of luck. We cannot switch to $ap-bq$ for larger $a$ and $b$ like before, because then the bound on $\lambda$ does not hold anymore.} in $I$. If $\Lambda$ is small, then $p+q$ is very close to $2\sqrt{n}$. More precisely, we know that
$
    p+q = \lceil 2\sqrt{n} \rceil + \lambda
$
for some unknown integer $0 \leq \lambda \leq \Lambda$ (\cite[Section 4]{hittmeirsubsetsum}).
Assuming that $m\in I$ divides $q-p$, we explained in \eqref{eqn:difference_of_squares} and \eqref{eqn:ap+bq} that one may write 
\begin{equation}
\label{eqn:close_to_sqrt}
\lceil 2\sqrt{n} \rceil + \lambda = p + q = c_m + k m^2,
\end{equation}
where $c_m^2=4n \bmod m^2$.
For obtaining all the square roots $c_m$, we first factor all numbers in the interval $I$, which can be done within the claimed runtime by using the sieve of Eratosthenes (\cite{harvey2026faster}). For each individual $m\in I$, we may then use Hensel lifting and the Chinese remainder theorem to compute the square roots of $4n$ modulo $m^2$. Each $m$ has at most $\bigo(\log(\Lambda)/\log(\log(\Lambda)))$ distinct prime divisors \cite[Theorem 11]{robin1983estimation}. We may assume that all $m\in I$ are coprime to $n$, or we may easily find a factor of $n$. It then follows that there are at most
\[
2^{\bigo(\log(\Lambda)/\log(\log(\Lambda)))}
\]
possible square roots $c_m$ of $4n$ modulo $m^2$, which is subexponential in $\log\Lambda$. So all square roots $c_m$ for all $m\in I$ can be computed within the claimed runtime.

From \eqref{eqn:close_to_sqrt}, we get that $k = (\lceil 2\sqrt{n} \rceil + \lambda - c_m)/m^2$.
So,
\[ \lceil 2\sqrt{n} \rceil/m^2 - 1 \leq k \leq (\lceil 2\sqrt{n} \rceil + \Lambda)/m^2. \]
This is a nice small interval of size $\bigo(\Lambda/m^2) = \bigo(\Lambda^{1/3})$.
However, the start and end points of this interval move for different values of $m \in I$.
This means that the values of $k$ that we want to try depend on $m$.
We work around this by defining $k=L+\bar{k}$ with $L:=\lfloor \lceil 2\sqrt{n} \rceil / m^2 \rfloor - 1$ and a suitable $0\leq \bar{k}\leq \Lambda/m_0^2+2$, where $m_0$ is the smallest integer in $I$. Using this notation, we rewrite \eqref{eqn:alpha_match2} (which now holds modulo $n$ due to $a=b=1$) to
\[ \alpha^{\frac{P^2}{m^2}(n+1 - c_m - Lm^2)} = \alpha^{\bar{k} P^2} \bmod n. \]

Note that we have $\Lambda/m_0^2+2\in \bigo(\Lambda^{1/3})$ for the bound on $\bar{k}$. We may thus apply the techniques developed in Section \ref{s:find_match} together with Proposition \ref{prop:bsgs_mod_n} to solve the congruence above. For each obtained match, we retrieve the corresponding values for $m, c_m$ and $k=L+\bar{k}$, compute a candidate for $p+q=c_m+km^2$ and try to factor $n$. Assuming that the order of $\alpha$ modulo $n$ is large enough (taking $\alpha=2$ will almost always work), this will factor $n$ within the stated runtime.

\begin{table}[htbp] 
\centering \caption{Empirical probability for $q-p$ having a divisor in $[\Lambda^{1/3},\,\Lambda^{1/3+\varepsilon}]$} 
\label{tab:small-prime-difference} 
\renewcommand{\arraystretch}{1.15} \setlength{\tabcolsep}{10pt} \begin{tabular}{ccrrrr} 
\toprule $\operatorname{bits}(n)$ & $\operatorname{bits}(\Lambda)$ & \multicolumn{4}{c}{$\varepsilon$} \\ 
\cmidrule(lr){3-6} & & $0.01$ & $0.02$ & $0.03$ & $0.04$ \\ 
\midrule 
\multirow{3}{*}{200} 
& 20 & 27\% & 40\% & 49\% & 51\% \\ 
& 40 & 29\% & 41\% & 48\% & 51\% \\ 
& 60 & 47\% & 54\% & 54\% & 56\% \\ 
\addlinespace 
\multirow{3}{*}{240} 
& 20 & 20\% & 34\% & 46\% & 53\% \\ 
& 40 & 27\% & 44\% & 50\% & 52\% \\ 
& 60 & 35\% & 45\% & 49\% & 50\% \\ 
\addlinespace 
\multirow{3}{*}{280} 
& 20 & 20\% & 38\% & 51\% & 56\% \\ 
& 40 & 36\% & 49\% & 52\% & 54\% \\ 
& 60 & 28\% & 37\% & 38\% & 38\% \\ 
\addlinespace 
\multirow{3}{*}{320} 
& 20 & 21\% & 35\% & 43\% & 50\% \\ 
& 40 & 27\% & 37\% & 45\% & 47\% \\ 
& 60 & 37\% & 46\% & 49\% & 50\% \\ 
\bottomrule 
\end{tabular} 
\end{table}
\begin{remark}
\normalfont
We conducted experiments to provide estimates for the probability of $q-p$ having a divisor in $I$. Our setup is as follows: We consider $n=pq$ with $200$, $240$, $280$ and $320$ bits, where $p$ and $q$ are close such that $\Lambda$ has $20$, $40$ or $60$ bits. For each combination of these parameters, we generate a sample of $100$ random $n$. For each such $n$, we check whether $q-p$ has a divisor in $I$ or not, considering four different values of the interval-length parameter $\varepsilon$. Table \ref{tab:small-prime-difference} reports the ``successes'', i.e., the percentage of those $n$ in each sample for which $q-p$ indeed has a divisor in $I$.

We observe a range of success probabilities from $20\%$ to $56\%$, with relatively stable results for varying sizes of $n$. Increasing $\varepsilon=0.01$ to $\varepsilon=0.02$ usually makes a big difference, whereas increasing $\varepsilon$ further to $0.04$ has diminishing benefits. This makes sense, as there is a proportion of numbers $n=pq$ with $q-p=2U$, where $U$ is the product of larger primes. These are exactly the numbers that will not have a divisor in $I$ for any reasonable choice of $\varepsilon$, and thus  cannot be factored by the method presented in this section. Nevertheless, these experiments support the conclusion that, for the choices $\varepsilon=0.03$ or $\varepsilon=0.04$, the method is successful around $50\%$ of the time.
\end{remark}

\section{Other applications of Theorem \ref{thm:mihailescu_tree}}
\label{s:other_applications}

\subsection{Fast matching with fractions}
Suppose we have an integer $n$ of unknown factorization and an element $\alpha \bmod n$.
Suppose we also have two lists $L_1,L_2$ of length $k$, containing rational numbers with numerators and denominators of size, say, $\bigo(n)$.
Suppose we want to know if there is a match:
\begin{equation}
    \label{alpha_match_rationals}
    \alpha^{x_i} = \alpha^{y_j} \bmod n,
\end{equation}
where $x_i \in L_1$ and $y_j \in L_2$.
Since the $x_i$ are fractions, we cannot compute their value modulo $\phi(n)$, so we cannot compute $\alpha^{x_i} \bmod n$ directly.
However, using the idea from Theorem \ref{thm:mihailescu_tree}, we can find a match as follows (without ever computing $\alpha^{x_i} \bmod n$ directly, which is pretty neat).

Write $x_i = v_i/w_i \in L_1$ and $y_j = s_j/t_j \in L_2$.
Let $P = \prod_i w_i$ and $Q = \prod_j t_j$.
Assume for simplicity that $\gcd(\ord_n(\alpha), PQ) = 1$.
Then \eqref{alpha_match_rationals} is equivalent to
\begin{equation}
\label{alpha_match_integers}
    \alpha^{Q \frac{P}{w_i} v_i} = \alpha^{P \frac{Q}{t_j} s_j} \bmod n.
\end{equation}
We now apply Theorem \ref{thm:mihailescu_tree} once to all $w_i$ and $t_j$ combined.
This will give us all $\alpha^{Q \frac{P}{w_i}} \bmod n$ and $\alpha^{P \frac{Q}{t_j}}$ in $\tbigo(k \log(n)^2)$, since $\log(PQ) \in \bigo(\log(n^{2k}))$.
Afterwards, we can compute all $\alpha^{Q \frac{P}{w_i} v_i} \bmod n$ and $\alpha^{P \frac{Q}{t_j} s_j} \bmod n$ in $\tbigo(k \log(n)^2)$. 

After we have found a match of \eqref{alpha_match_integers} using Proposition \ref{prop:bsgs_mod_n} (or Proposition \ref{prop:bsgs_mod_primes} if we want to look for matches modulo divisors of $n$), we also get a solution of \eqref{alpha_match_rationals}.

\subsection{Fast order computation in $\F_p^*$ given the factorization of $p-1$}
Suppose that $p$ is a prime and $a \in \F_p^*$.
Suppose that we are given the prime factorization of $p-1 = \prod_{i = 1}^r p_i^{e_i}$.
Then there is a standard algorithm that computes $\ord_p(a)$.
Namely, for each $i$, compute $b_i = a^{(p-1)/p_i^{e_i}} \bmod p$ and then find the smallest $j_i$ such that $b_i^{p_i^{j_i}} = 1 \bmod p$.
The cost per $i$ is $\tbigo(\log(p)^2)$, hence $\tbigo(r \log(p)^2)$ in total, which is $\tbigo(\log(p)^3)$ in the worst case.
However, we already saw in Proposition \ref{prop:fast_exact_order} that we can do this much more efficiently.

\begin{theorem}
\label{thm:fast_order}
    Suppose that $p$ is a prime and $a \in \F_p^*$.
    Assume that we are given the prime factorization of $p-1 = \prod_{i = 1}^r p_i^{e_i}$.
    Then there is a deterministic algorithm that computes $\ord_p(a)$ in $\tbigo(\log(p)^2)$.
\end{theorem}

One can also present this algorithm for general groups $G$ instead of for the special case of $G = \F_p^*$.
Define $\exp(G)$ to be the \textit{exponent} of $G$, i.e. the smallest $\lambda > 0$ such that $g^{\lambda} = e$ for all $g \in G$.

\begin{theorem}
\label{thm:fast_order_general}
    Let $G$ be a finite group and let $a \in G$.
    Suppose that we are given the prime factorization of $\exp(G)$.
    Then there is an algorithm that computes $\ord_G(a)$ in $\tbigo(\log(\exp(G)))$ operations in $G$.
\end{theorem}

This sounds quite optimal in the general case (up to lower order terms at least).

Theorem \ref{thm:fast_order} also provides a $\tbigo(\log(p)^2)$ worst case bound for the Pocklington primality test \cite{pocklington1914determination}, assuming the factorization of $p-1$ is given, and that we have access to an element of large enough order modulo $p$.
As mentioned earlier, the same idea was presented in Section 6.4 of \cite{mihailescu1997cyclotomy}.
However, in many sources like \cite[Algorithm 4.1.7]{crandall2005prime}, the subroutine that computes the order of an element $a \bmod p$ uses the `naive' strategy, described at the start of this subsection.

One of the extreme cases is \textit{primorial primes}. These are primes of the form $p = (\prod_{i=1}^n p_i) \pm 1$, where $p_1, \dots, p_n$ are the first $n$ primes.
If we consider the case $p = (\prod_{i=1}^n p_i) + 1$ specifically, then we see that $p-1$ has roughly $\log(p)/\log(\log(p))$ prime divisors.
Thus, the method from \cite[Algorithm 4.1.7]{crandall2005prime} would indeed be cubic in this case.
PrimeGrid \cite{PrimeGrid} hosts a large distributed search to find primorial primes (and many other types of primes).
PrimeGrid uses the openPFGW \cite{OpenPFGW} software to perform an efficient variant of the Pocklington test on the primorial pseudoprimes.
The first time we found another occurrence of the algorithm from Theorem \ref{thm:fast_order} was in the source code of openPFGW.
Thanks to the help of Mark Rodenkirch, the current maintainer of openPFGW, and Preda Mihăilescu, we were eventually able to locate the source \cite[Section 6.4]{mihailescu1997cyclotomy}, whose ideas were used in the openPFGW implementation.

\vspace{12pt}
\noindent
\textbf{AI Disclosure.} The authors used AI tools (Microsoft 365 Copilot, OpenAI's ChatGPT and Anthropic's Claude) for literature search and for the implementation of the main algorithm and the experiments.

\addcontentsline{toc}{section}{References}

\bibliographystyle{plainurl}
\bibliography{bibliography.bib}

\end{document}